\documentclass[a4paper, 12pt]{amsart}
\usepackage{amssymb}
\usepackage{amsthm}
\usepackage{amsmath}
\usepackage{tikz}
\usepackage{graphicx}
\usepackage{caption}
\usepackage{subcaption}
\usepackage{diagbox}
\usepackage{url}
\usepackage[utf8]{inputenc}
\usepackage[english]{babel}
\usepackage[shortlabels]{enumitem}
\usepackage{comment}
\usepackage[table]{xcolor}
\usepackage{nicematrix}

\newcommand{\Filip}[1]{{\color{blue} \sf $\diamondsuit$ [#1]}}
\newcommand{\Samuel}[1]{{\color{magenta} \sf $\spadesuit$ [#1]}}

\newcommand{\supp}{\mathrm{supp}}

\DeclareMathOperator{\HS}{\mathrm{HS}}

\newtheorem{theorem}{Theorem}[section]
\newtheorem{corollary}[theorem]{Corollary}
\newtheorem{lemma}[theorem]{Lemma}
\newtheorem{conjecture}[theorem]{Conjecture}
\newtheorem{proposition}[theorem]{Proposition}

\theoremstyle{definition}
\newtheorem{definition}[theorem]{Definition}
\newtheorem{example}[theorem]{Example}

\usepackage[bookmarksnumbered=true]{hyperref} 
\hypersetup{
     colorlinks = true,
     linkcolor = blue,
     anchorcolor = blue,
     citecolor = blue,
     filecolor = blue,
     urlcolor = blue
}

\title[Gr\"obner Bases of Generic ideals via Determinantal Methods]{Gr\"obner Bases of Generic ideals via Determinantal Methods}

\author[F. Jonsson Kling, S. Lundqvist, F. Mohammadi, and M. Orth]{Filip Jonsson Kling, Samuel Lundqvist, Fatemeh Mohammadi, and Matthias Orth}

\begin{document}

\begin{abstract}
We study the structure of the reduced Gr\"obner bases of ideals generated by generic forms with respect to the degree reverse lexicographic order. We conjecture that every element of such a Gr\"obner basis has maximal support, meaning that every standard monomial of the corresponding degree appears with a non-zero coefficient. We show that this conjecture implies 
Fr\"oberg's conjecture and the stronger conjecture by Moreno-Soc\'ias,
and we prove it in the case of two variables.
Our approach relies on expressing the coefficients of 
the reduced Gr\"obner basis as minors of Macaulay matrices. For generic Artinian complete intersections, we identify a distinguished family of minors whose non-vanishing is equivalent to Moreno-Soc\'ias's conjecture and yields explicit
determinantal formulas for the reduced Gr\"obner basis.
\end{abstract}

\maketitle

\section{Introduction}\label{sec:intro}
Understanding the algebraic and combinatorial structure of ideals generated by generic forms is a fundamental problem in commutative algebra. Two longstanding conjectures in this direction are Fr\"oberg's conjecture \cite{froberg1985inequality}, which predicts the Hilbert series of the corresponding
quotient rings, and Moreno-Soc\'ias's conjecture \cite{MorenoSociasConjecture}, which predicts the structure of their initial ideals with respect to the degree reverse lexicographic order. It is known from Pardue \cite{pardue2010generic} that Moreno-Soc\'ias's conjecture implies Fr\"oberg's conjecture. 

More precisely, let $I=(f_1,\ldots, f_r)$ be an ideal generated by generic forms of degrees $d_1,\dots,d_r$ in a standard graded
polynomial ring $R=\mathbf{k}[x_1,\dots,x_n]$ over a field $\mathbf{k}$ of
characteristic zero. Fr\"oberg's conjecture predicts that the Hilbert series of $R/I$ is given by
\[
\mathrm{HS}(R/I;t)=\left[ \frac{\prod_{i=1}^{r}(1-t^{d_i})}{(1-t)^n}\right]_+,
\]
where $[\cdot]_+$ denotes truncation at the first non-positive
coefficient. The conjecture is known to be true when $n \leq 3$ \cite{ANICK1986235,froberg1985inequality} and when $r=n+1$ \cite{Stanley1980WeylGT}. The case $n=4$ was recently treated \cite{vlado}. In the equigenerated case more is known, for instance, see \cite{ Aubry1995392, BoijDannetunLundqvist, Hochster01011987, NENASHEV2017272}.  

Moreno-Soc\'ias's conjecture states in turn that the initial
ideal of $I$ with respect to the degree reverse lexicographic
order is almost reverse lexicographic. Also here the conjecture is true when $n \leq 3$ \cite{cimpoeas2007generic, MorenoSociasConjecture}. Moreover, there are results known for particular degree sequences of the generators, see \cite{Generic, Cho_Park}. We also refer to \cite{kuzmanovski} for a recent treatment on the conjecture.

For a given homogeneous ideal $I$, a standard way to compute
its initial ideal and Hilbert series is to compute a
Gr\"obner basis. The leading monomials of the Gr\"obner
basis elements generate the initial ideal, and counting
the standard monomials in each degree gives the Hilbert
series of $R/I$. Thus, in each degree, Fr\"oberg's
conjecture predicts how many standard monomials there
are, whereas Moreno-Soc\'ias's conjecture predicts
which monomials they are.

Considerably less is known about the structure of the
Gr\"obner basis elements themselves, that is, \emph{the structure of the Gr\"obner bases for almost all ideals}. The only complete result that we are aware of is the case of 
two generic forms in two variables \cite{aguirre_etal}, where a recursive description is given. A related result concerns the  Gr\"obner basis for $n+1$ powers of general linear forms, which is determined with respect to a suitable change of coordinates \cite{Kling2026,kling2026grobner}.

Since the tail of
each element of the reduced Gr\"obner basis is a linear
combination of standard monomials, it is natural to ask
which of these monomials occur with non-zero coefficients
when the generators of $I$ are generic.

We conjecture (Conjecture~\ref{conj:Non-vanishing_tails}) that every element $g$ of degree $d$ in the
reduced degree reverse lexicographic Gr\"obner basis of a
generic ideal has maximal support, that is, $$|{\rm supp}(g)|=\dim_{\mathbf{k}}((R/I)_d)+1.$$ Equivalently, every standard monomial of degree $d$ appears
with a non-zero coefficient in the tail of $g$. 

We show that the maximal support conjecture implies
Moreno-Soc\'ias's conjecture
(Theorem~\ref{thm:Max_support_gives_MS}) and,
consequently, Fr\"oberg's conjecture.
Moreover, extending an observation of Pardue
\cite[p.~583]{pardue2010generic} for Moreno-Soc\'ias's
conjecture, we show that it suffices to establish the
maximal-support conjecture for generic Artinian complete
intersections (Theorem~\ref{thm:equiv_conjectures}).

Our approach is based on the Macaulay matrices associated
with the generators of the ideal. Although it is well known that Gr\"obner bases
can be computed by Gaussian elimination on Macaulay matrices,
we make this connection explicit by expressing the
coefficients of the reduced Gr\"obner basis
elements as minors of these matrices. Consequently, questions
concerning the leading monomials and the support of generic
Gr\"obner basis elements can be translated into questions
about the non-vanishing of certain minors. 

In Section~\ref{sec:two-variables}, we study the case
of two variables, where both Fr\"oberg's and
Moreno-Soc\'ias's conjectures are known to hold.
We prove the maximal-support conjecture in this
setting (Theorem~\ref{thm:Non-vanishing_tails_n=2}) and obtain explicit determinantal descriptions
of the generic Gr\"obner basis elements. Moreover, for
generic complete intersections in two variables, we
relate these determinantal expressions to the
subresultants of the dehomogenized generators.
In more than two variables, an additional difficulty arises from
the linear dependencies among the columns 
of the Macaulay matrices.
In Section~\ref{sec:conjectures}, we address this issue for generic Artinian complete
intersections by identifying a distinguished set of columns in
each degree.~Together with the rows predicted by Moreno-Soc\'ias'
conjecture, these columns determine a distinguished family
of minors whose simultaneous non-vanishing is equivalent
to Moreno-Soc\'ias's conjecture and yields explicit
determinantal formulas for the reduced Gr\"obner basis.~Moreover,~the maximal-support conjecture can then be
expressed in terms of the non-vanishing of additional
minors obtained by replacing a single row in each of
the distinguished~minors.

The paper is organized as follows.
In Section~\ref{sec:preliminaries}, we introduce the necessary notation and
establish the connection between Gr\"obner bases and
minors of Macaulay matrices.
Section~\ref{sec:two-variables} treats the case of two variables.
In Section~\ref{sec:conjectures}, we study generic Artinian complete
intersections and formulate our determinantal conjectures.

\section{Preliminaries and first observations}\label{sec:preliminaries} 

Throughout this article we will work over a standard graded polynomial ring $R=\mathbf{k}[x_1,\dots, x_n]$ where $\mathbf{k}$ is a field of characteristic zero. Unless otherwise stated, we assume that
the degrees of the generators satisfy
$2\leq d_1\leq\cdots\leq d_r$. We briefly recall some facts about Gr\"obner bases and refer to \cite{CoxLittleOShea2015} for further details.

\begin{definition}
The \emph{degree reverse lexicographic order} is the monomial order satisfying that
\[
x_1^{\alpha_1}\cdots x_n^{\alpha_n} > x_1^{\beta_1}\cdots x_n^{\beta_n}
\]
if $\alpha_1+\cdots+ \alpha_n>\beta_1 + \cdots + \beta_n$ or $\alpha_1+\cdots+ \alpha_n=\beta_1 + \cdots + \beta_n$ and the rightmost non-zero entry of the vector $(\alpha_1-\beta_1,\dots,\alpha_n-\beta_n)$ is negative.
\end{definition}

One can of course ask the same question we do for other monomial orders, but we will exclusively work with the degree reverse lexicographic order and that will always be assumed to be the underlying order unless otherwise stated. 

Given a monomial order and a non-zero polynomial $f$, its leading monomial $\mathrm{LM}(f)$ is then the largest monomial appearing in $f$ with a non-zero coefficient. For an ideal $I$, one can then define its initial ideal as the monomial ideal generated by all leading monomials of polynomials in $I$,
\[
\mathrm{in}(I)=(\mathrm{LM}(f) \; | \; f\in I).
\]

The usual way to compute an initial ideal is via a Gr\"obner basis.

\begin{definition}
Let $I$ be an ideal in $\mathbf{k}[x_1,\dots, x_n]$. A finite set $G\subset I$ is a \emph{Gr\"obner basis} for $I$ if
\[
\mathrm{in}(I) = (\mathrm{LM}(g) \; | \; g\in G).
\]
The Gr\"obner basis $G$ is called \emph{minimal} if the set of $\mathrm{LM}(g)$ for $g\in G$ is the minimal generating set of $\mathrm{in}(I)$. It is called \emph{reduced} if it is minimal and, for each $g\in G$, the coefficient of $\mathrm{LM}(g)$ in $g$ is $1$, and the set of tail monomials $\mathrm{supp}(g) \setminus \{\mathrm{LM}(g)\}$ is disjoint from $\mathrm{in}(I)$. Recall here that the support $\mathrm{supp}(g)$ of $g$ is the set of all monomials in $g$ having a non-zero coefficient.
\end{definition}

The reduced Gr\"obner basis of a non-zero polynomial ideal is unique for any fixed term order. We are interested in how this Gr\"obner basis looks like when the polynomials generating the ideal are generic.

\begin{definition}
A homogeneous polynomial is called a \emph{form}. A property $\mathcal{P}$ is said to hold for \emph{generic forms}
$f_1,\ldots,f_r$ of degrees $d_1,\ldots,d_r$ if there exists a
non-empty Zariski open subset
\[
    U\subseteq R_{d_1}\times\cdots\times R_{d_r}
\]
such that $\mathcal{P}$ holds for every tuple
$(f_1,\ldots,f_r)\in U$.
\end{definition}

To work with generic forms, we introduce algebraically independent
indeterminates $a_{i,j}$ over $\mathbf{k}$, one for each monomial
of degree $d_i$ and each $i=1,\ldots,r$. We can then write
\[
f_i=\sum_{j=1}^{N_i} a_{i,j}m_{i,j}
    \in \mathbf{k}(a_{i,j})[x_1,\ldots,x_n],
    \qquad
    N_i=\binom{n+d_i-1}{d_i},
\]
where $m_{i,j}$ denotes the $j$:th largest monomial of degree $d_i$. To establish that a property holds generically, it suffices to
show that it holds whenever a finite collection of non-zero
polynomials in the coefficients $a_{i,j}$ are simultaneously
non-zero. Since $\mathbf{k}$ is infinite, such a specialization
of the coefficients to elements of $\mathbf{k}$ always exists. 
Hence we will say generic forms $f_1,\dots, f_r$ with coefficients $a_{i,j}$ in $\mathbf{k}[x_1,\dots, x_n]$. 
By Moreno-Socías conjecture, we expect that the initial ideal of an ideal generated by generic forms should satisfy the following property.

\begin{definition}
A monomial ideal $J$ is called \emph{almost reverse lexicographic} if given a minimal generator $m$ of $J$ and a monomial $m'$ of the same degree that is larger than $m$ in the degree reverse lexicographic order, then $m'\in J$.
\end{definition}

For any degree sequence $\mathbf{d}=(d_1,\dots, d_r)$,
there exists a unique almost reverse lexicographic ideal $J_{\mathbf{d}}$ with the  Hilbert series predicted by Fr\"oberg's conjecture, see~\cite[Cor.~6]{pardue2010generic}. Moreno-Socías's conjecture can then be stated as follows: if $I=(f_1,\dots, f_r)$ is a generic ideal defined by forms with degree sequence $\mathbf{d}$, then $\mathrm{in}(I)=J_{\mathbf{d}}$.

To prove Moreno-Socías's conjecture for any degree sequence in any number of variables, it suffices to prove it for Artinian complete intersections, that is, ideals minimally generated by $n$ forms $f_1,\dots, f_n$ in $R=\mathbf{k}[x_1,\dots, x_n]$ such that $\dim_{\mathbf{k}}(R/(f_1,\dots, f_n))$ is finite.~The main example of such an ideal that will play a crucial role later, is the Artinian monomial complete intersection $I_{\mathbf{d}}=(x_1^{d_1},\dots, x_n^{d_n})$. For the reduction to Artinian complete intersections,~see~\cite[p.~583]{pardue2010generic}.

An object strongly connected to Gr\"obner bases is the Macaulay matrix.

\begin{definition}
Let $f_1,\dots, f_r\in \mathbf{k}[x_1,\dots, x_n]$ be forms of degree $d_1,\dots, d_r$ and let $d$ be a positive integer. A \emph{Macaulay matrix} $M(f_1,\dots, f_r; d)$ of the forms $f_1,\dots, f_r$ in degree $d$ is the matrix obtained by having columns indexed by all polynomials $m\cdot f_i$ in some order where $m$ is a monomial of degree $d-d_i$, rows indexed by all monomials of degree $d$ in some order, and where the entry in position $(m', m\cdot f_i)$ is the coefficient of $m'$ in $m\cdot f_i$.
\end{definition}

For our purposes, the ordering of the rows and columns of a Macaulay matrix will not play a crucial role, so we will pick any Macaulay matrix for some given forms and a given degree for the Macaulay matrix of those forms in that degree.

\begin{example}\label{ex:3_squares_n=3}
Let $f_1,f_2,f_3$ be three polynomials of degree two in three variables with generic coefficients $a_{i,j}$. They have Macaulay matrices in degree two and three given by
\[
\resizebox{1.01\linewidth}{!}{$\displaystyle
M(f_1,f_2,f_3;2)=
\begin{bmatrix}
a_{1,1} & a_{2,1} & a_{3,1}\\
a_{1,2} & a_{2,2} & a_{3,2}\\
a_{1,3} & a_{2,3} & a_{3,3}\\
a_{1,4} & a_{2,4} & a_{3,4}\\
a_{1,5} & a_{2,5} & a_{3,5}\\
a_{1,6} & a_{2,6} & a_{3,6}
\end{bmatrix},
\qquad
M(f_1,f_2,f_3;3)=
\begin{bmatrix}
a_{1,1}&0&0&a_{2,1}&0&0&a_{3,1}&0&0\\
a_{1,2}&a_{1,1}&0&a_{2,2}&a_{2,1}&0&a_{3,2}&a_{3,1}&0\\
a_{1,3}&a_{1,2}&0&a_{2,3}&a_{2,2}&0&a_{3,3}&a_{3,2}&0\\
0&a_{1,3}&0&0&a_{2,3}&0&0&a_{3,3}&0\\
a_{1,4}&0&a_{1,1}&a_{2,4}&0&a_{2,1}&a_{3,4}&0&a_{3,1}\\
a_{1,5}&a_{1,4}&a_{1,2}&a_{2,5}&a_{2,4}&a_{2,2}&a_{3,5}&a_{3,4}&a_{3,2}\\
0&a_{1,5}&a_{1,3}&0&a_{2,5}&a_{2,3}&0&a_{3,5}&a_{3,3}\\
a_{1,6}&0&a_{1,4}&a_{2,6}&0&a_{2,4}&a_{3,6}&0&a_{3,4}\\
0&a_{1,6}&a_{1,5}&0&a_{2,6}&a_{2,5}&0&a_{3,6}&a_{3,5}\\
0&0&a_{1,6}&0&0&a_{2,6}&0&0&a_{3,6}
\end{bmatrix}
$}
\]

Here the rows are indexed by the monomials of degree two and three, respectively, in decreasing reverse lexicographic order. The columns are grouped according to the generators
$f_1,f_2,f_3$, and within each group they are ordered according
to the decreasing reverse lexicographic order of the multiplying
monomials. 
\end{example}

We will see that minors of Macaulay matrices will play a crucial role later. When the forms $f_1,\dots, f_r$ are understood, for a sequence of indices $\alpha$, we will denote by $[\alpha]_d$ the minor of $M(f_1,\dots, f_r;d)$ obtained by choosing the rows with indices in $\alpha$. If the columns also need to be chosen, we will use the notation $[\alpha|\beta]_d$ for columns with indices in $\beta$. For instance, in the above example we have
\[
[136]_2 = [136|123]_2 = \begin{bmatrix}
a_{1,1} & a_{2,1} & a_{3,1} \\
a_{1,3} & a_{2,3} & a_{3,3} \\
a_{1,6} & a_{2,6} & a_{3,6} 
\end{bmatrix}.
\]
Further, when it is clear which Macaulay matrix $\alpha$ and $\beta$ index, we will sometimes omit the degree subscript and simply write $[\alpha| \beta]$.

It is well known that any Gr\"obner basis element can be obtained by performing Gaussian elimination on Macaulay matrices since the resulting columns will still describe elements in the ideal. However, we have not seen an explicit description of how all coefficients of the resulting Gr\"obner basis elements look like in terms of the original Macaulay matrix.

\begin{proposition}\label{prop:General_GB_element_from_matrix}
Let $I=(f_1,\ldots,f_r)\subseteq R$ be a homogeneous ideal,
where $\deg(f_i)=d_i$.
Then there exists a minimal Gr\"obner basis $G$ of $I$
such that, for every positive integer $d$, the coefficients
of each element of $G$ of degree $d$ are signed minors
of the Macaulay matrix $M(f_1,\ldots,f_r;d)$.
\end{proposition}

\begin{proof}
Fix a positive integer $d$ and set $D=\dim_{\mathbf{k}}I_d$. Since the columns of $M(f_1,\dots, f_r;d)$ span $I_d$, we may choose a subset of columns forming a basis of $I_d$. Let $M'(f_1,\ldots,f_r;d)$ denote the submatrix consisting
of these columns. Let $\alpha$ denote the indices of the rows corresponding
to the monomials in $\mathrm{in}(I)_d$.
The coordinate projection
$
    I_d\longrightarrow\mathbf{k}^{\alpha}
$
is injective, since no non-zero element of $I_d$ can be
supported entirely on standard monomials.
As both spaces have dimension $D$, this projection is
an isomorphism.
Hence, after reordering the rows, we may write
\[
M'(f_1,\dots, f_r;d) = \begin{pmatrix}
A \\
B
\end{pmatrix}
\]
where $A$ is an invertible $D\times D$ matrix whose rows are indexed by $\alpha$. Multiplying with $\mathrm{adj}(A)$ from the right then gives
\[
M'(f_1,\dots, f_r;d)\cdot \mathrm{adj}(A) = \begin{pmatrix}
\det(A)I \\
\tilde{B}
\end{pmatrix}.
\]
By cofactor expansion, the $(i,j)$-th entry of
$\widetilde{B}=B\operatorname{adj}(A)$ is the determinant
of the matrix obtained from $A$ by replacing its $j$-th
row with the $i$-th row of $B$.
Consequently,
\[
\widetilde{B}_{i,j}=(-1)^{D+j}[1\cdots\widehat{j}\cdots D(D+i)]_d,
\]
where the minor is taken with respect to the selected
columns of $M(f_1,\ldots,f_r;d)$.

Since $(\mathrm{adj}(A))_{i,j}= (-1)^{i+j}[1\cdots \hat{j}\cdots D
\mid 1\cdots \hat{i}\cdots D]_d$ by definition,
the expression for $\tilde{B}_{i,j}$ follows by comparing
\[
\tilde{B}_{i,j}= (B\cdot \mathrm{adj}(A))_{i,j}= \sum_{\ell=1}^D B_{i,\ell} (-1)^{j+\ell}[1\cdots \hat{j}\cdots D\mid 1\cdots \hat{\ell}\cdots D]_d
\]
with the expansion of $[1\cdots \hat{j}\cdots D(D+i)]_d$ along its last row. 

Let $g_1,\ldots,g_D$ be the polynomials corresponding
to the columns of
$
\textstyle{\begin{pmatrix}
\det(A)I_D \\
\tilde{B}
\end{pmatrix}}
$
and let $m_j$ denote the monomial indexing the $j$:th
row of $A$.
By construction, $g_j\in I_d$ and $m_j$ is the only
monomial in the support of $g_j$ belonging to
$\mathrm{in}(I)$.
It follows that $\mathrm{LM}(g_j)=m_j$.
Selecting those $g_j$ for which $m_j$ is a minimal
generator of $\mathrm{in}(I)$ and repeating this
construction in each relevant degree gives the desired
minimal Gr\"obner basis of $I$. 
\end{proof}

The proof of Proposition~\ref{prop:General_GB_element_from_matrix}
also gives an explicit determinantal formula for the elements
of a minimal Gr\"obner basis, as stated in the following corollary.

\begin{corollary}\label{cor:GB_description_from_matrix}
Let $I=(f_1,\ldots,f_r)\subseteq R$ be a homogeneous ideal, where $\deg(f_i)=d_i$ and fix a positive
integer $d$. 
Let $\alpha$ denote the indices of all monomials inside $(\mathrm{in}(f_1,\dots, f_r))_d$ and let $\beta$ index a basis
of the column space of $M(f_1,\ldots,f_r;d)$. By the proof of Proposition~\ref{prop:General_GB_element_from_matrix},
we have $[\alpha\mid\beta]_d\neq 0$. 
After reordering the rows, we may assume that $\alpha$
consists of the first $D$ rows, where
$D=\dim_{\mathbf{k}}I_d$.
Then there exists a minimal Gr\"obner basis $G$ of $I$
such that each minimal generator $g$ of $G$ of degree $d$ 
can be written as 
\[
g = [1\cdots D|\beta]_d m_j + (-1)^{D + j}\left(\sum_{i=D+1}^{\binom{d+n-1}{n-1}}[1\cdots \hat{j}\cdots D \;i|\beta]_d \; m_i \right)
\]
where the monomial $m_i$ is indexing the $i$:th row of $M(f_1,\dots, f_r;d)$. Further, the reduced Gr\"obner basis for $(f_1,\dots, f_r)$ is obtained by dividing each $g$ of that form by its leading coefficient. 
\end{corollary}

\begin{example}\label{ex:squares_CI_n=2}
Consider three generic forms $f_1,f_2,f_3$ of degree two
in three variables as in Example~\ref{ex:3_squares_n=3}.
They have the expected initial ideal
\[
\mathrm{in}(f_1,f_2,f_3)
=(x^2,xy,y^2,xz^2,yz^2,z^4),
\]
as can be verified by the specialization below.
Since both $M(f_1,f_2,f_3;2)$ and $M(f_1,f_2,f_3;3)$
have rank equal to their number of columns,
Corollary~\ref{cor:GB_description_from_matrix}
gives the following Gr\"obner basis:
\begin{align*}
g_1 &= [123]_2 x^2+[234]_2 xz+[235]_2 yz+[236]_2 z^2,\\
g_2 &= [123]_2 xy-[134]_2 xz-[135]_2 yz-[136]_2 z^2,\\
g_3 &= [123]_2 y^2+[124]_2 xz+[125]_2 yz+[126]_2 z^2,\\
g_4 &= [123456789]_3 xz^2-[12345679(10)]_3 z^3,\\
g_5 &= [123456789]_3 yz^2+[12345678(10)]_3 z^3,\\
g_6 &= [1\cdots(15)|1\cdots 6 8 \cdots (12)(14)(16)(17)(18)]_4z^4.
\end{align*}
The choice for the coefficient of $g_6$ that avoids the columns indexed by the forms $x^2f_2, x^2f_3$ and $y^2f_3$ will be explained later in Conjecture \ref{conj:GB_for_CI_conj}. 

For a concrete specialization, consider the complete
intersection defined by
\[
f_1=x^2,\quad f_2=(x+y)^2,\quad
f_3=x^2+3xy+5y^2-5xz-3yz-z^2.
\]
Applying the above determinantal formulas to the
Macaulay matrices gives
\begin{align*}
g_1 &= 7x^2,                    & g_4 &= -5xz^2-3z^3, \\
g_2 &= 7xy+5xz+3yz+z^2,         & g_5 &= -5yz^2+z^3, \\
g_3 &= 7y^2-10xz-6yz-2z^2,      & g_6 &= z^4.
\end{align*}
For example, the corresponding Macaulay matrix in degree two is
\[
M(f_1,f_2,f_3;2)=
\scalebox{0.95}{$\begin{bmatrix}
1 & 1 & 1\\
0 & 2 & 3\\
0 & 1 & 5\\
0 & 0 & -5\\
0 & 0 & -3\\
0 & 0 & -1
\end{bmatrix}$}
\]
and the calculation used to determine $g_3$ is
\begin{align*}
g_3&= \begin{vmatrix}
1 & 1 & 1\\
0 & 2 & 3\\
0 & 1 & 5
\end{vmatrix}y^2 + 
\begin{vmatrix}
1 & 1 & 1\\
0 & 2 & 3\\
0 & 0 & -5
\end{vmatrix}xz +
\begin{vmatrix}
1 & 1 & 1\\
0 & 2 & 3\\
0 & 0 & -3
\end{vmatrix}yz + 
\begin{vmatrix}
1 & 1 & 1\\
0 & 2 & 3\\
0 & 0 & -1
\end{vmatrix}z^2 \\
&=7y^2-10xz-6yz-2z^2.
\end{align*}
In particular, none of the predicted leading
coefficients vanishes, and hence the specialization
attains the expected initial ideal.
\end{example}

The specific forms appearing in Example \ref{ex:squares_CI_n=2} are general enough to verify that the initial ideal is almost reverse lexicographic. However, by choosing $f_1=x^2$, we lose a property that we expect the fully generic Gr\"obner basis to have. In that example, the first Gr\"obner basis element $g_1=7x^2$ is supported on a single monomial. 
Since the Macaulay matrix in degree two is a generic
$6\times 3$ matrix, all its maximal minors are generically
non-zero. Together with the above computation in degree three,
this shows that, for three generic quadrics in three variables,
every Gr\"obner basis element obtained from Corollary~\ref{cor:GB_description_from_matrix}
contains all standard monomials of the corresponding degree
with non-zero coefficients.

Motivated by this observation, we make the following conjecture.
\begin{conjecture}\label{conj:Non-vanishing_tails}
Let $I=(f_1,\dots, f_r)$ be a generic ideal in $R=\mathbf{k}[x_1,\dots, x_n]$ and fix an integer $d$. 
Then, with respect to the degree reverse lexicographic order, every reduced Gr\"obner basis element $g\in I$ of degree $d$ has maximal support,~i.e., 
\[
|\supp(g)|=\dim_{\mathbf{k}}((R/I)_d) + 1.
\]
\end{conjecture}

By Corollary~\ref{cor:GB_description_from_matrix}, on the open subset where the initial ideal
and the chosen column bases of the Macaulay matrices are fixed,
having maximal support is equivalent to the non-vanishing of
finitely many minors.
Hence, to establish the conjecture for
a given degree sequence, it suffices to show that each of the
corresponding minors is a non-zero polynomial in the coefficients
of the generators. In particular, a single example exhibiting a non-zero coefficient is enough to verify the conjecture for that coefficient and that degree sequence and different specializations may
be used to establish the non-vanishing of different minors.

We now show that Conjecture \ref{conj:Non-vanishing_tails} implies Moreno-Socías's conjecture.

\begin{theorem}\label{thm:Max_support_gives_MS}
Let $G$ be the reduced degree reverse lexicographic Gr\"obner basis of a homogeneous ideal $I$ of $R=\mathbf{k}[x_1,\dots, x_n]$. If all $g\in G$ have support in $\dim_{\mathbf{k}}((R/I)_{\deg(g)})+1$ monomials, then the initial ideal $\mathrm{in}(I)$ is almost reverse lexicographic.
\end{theorem}

\begin{proof}
Assume for a contradiction that $\mathrm{in}(I)$ is not almost reverse lexicographic. Then there exists a degree $d$, a monomial $m$ of degree $d$ that is not in $\mathrm{in}(I)$, and a Gr\"obner basis element $g$ of degree $d$ with leading term $m'$ which is smaller than $m$. The fact that $m$ is not in $\mathrm{in}(I)$ implies that $m$ is a standard monomial of $I$. But $g$ being an element of the reduced Gr\"obner basis with support in $\dim_{\mathbf{k}}((R/I)_{d})+1$ monomials gives that $g$ must have a non-zero coefficient in front of $m'$ and all standard monomials of degree $d$, in particular $m$.~This  contradicts that $g$ has $m'$ as leading monomial and not $m$. Thus $\mathrm{in}(I)$ is almost reverse lexicographic.
\end{proof}

Stated in another way, Conjecture \ref{conj:Non-vanishing_tails} is saying that there is nothing special with the leading coefficient of the Gröbner basis. If we believe that one particular minor should be non-zero, then so should the rest of them.
For describing the Gr\"obner basis elements, 
the following classical constructions can be useful.

\begin{definition}
Given any pair of univariate polynomials $$p=a_0x^{d_1} + a_1x^{d_1-1} + \cdots + a_{d_1}\quad\text{and}\quad q=b_0x^{d_2} + b_1x^{d_2-1} + \cdots + b_{d_2},$$ 
their \emph{resultant} is defined as the determinant of the corresponding Macaulay matrix in degree $d_1+d_2-1$,
\[
\scalebox{0.95}{$\mathrm{Res}(p,q) = |M(p,q;d_1+d_2-1)| = 
\begin{vmatrix}
a_0 & 0 & \cdots & 0 &  b_0 & 0 & \cdots & 0 \\
a_{1} & a_0 & \ddots & 0 & b_{1} & b_0 & \ddots & 0 \\
\vdots & \vdots & \ddots & \vdots & \vdots & \vdots &\ddots & \vdots \\
0 & 0 & \cdots & a_{d_1-1} & 0 & 0 & \cdots  & b_{d_2-1}\\
0 & 0 & \cdots & a_{d_1} & 0 & 0  & \cdots & b_{d_2} 
\end{vmatrix}.
$}\]
Equivalently, by adding $x^{d_1+d_2-i}$ times the $i$:th row to the last, the resultant can be expressed as
\[
\scalebox{0.95}{$\mathrm{Res}(p,q) = \begin{vmatrix}
a_0 & 0 & \cdots & 0 &  b_0 & 0 & \cdots & 0 \\
a_{1} & a_0 & \ddots & 0 & b_{1} & b_0 & \ddots & 0 \\
\vdots & \vdots & \ddots & \vdots & \vdots & \vdots &\ddots & \vdots \\
0 & 0 & \cdots & a_{d_1-1} & 0 & 0 & \cdots  & b_{d_2-1}\\
x^{d_2-1}p & x^{d_2-2}p & \cdots & p & x^{d_1-1}q & x^{d_1-2}q  & \cdots & q 
\end{vmatrix}.
$}\]
For $0\leq i <d_1$, the $i$:th \emph{subresultant} of $p$ and $q$ is then given by the polynomial $\mathrm{Subres}_i(p,q)(x)$ which equals
\[
\scalebox{0.95}{$\begin{vmatrix}
a_0 & 0 & \cdots & 0 &  b_0 & 0 & \cdots & 0 \\
a_{1} & a_0 & \ddots & 0 & b_{1} & b_0 & \ddots & 0 \\
\vdots & \vdots & \ddots & \vdots & \vdots & \vdots &\ddots & \vdots \\
a_{d_1+d_2-2i-2} & a_{d_1+d_2-2i-3} & \cdots & a_{d_1-i-1} & b_{d_1+d_2-2i-2} & b_{d_1+d_2-2i-3} & \cdots  & b_{d_2-i-1}\\[0.5em]
x^{d_2-i-1}p & x^{d_2-i-2}p & \cdots & p & x^{d_1-i-1}q & x^{d_1-i-2}q  & \cdots & q 
\end{vmatrix}.$}
\]
That is, $\mathrm{Subres}_i(p,q)(x)$ is obtained from the second defining matrix of the resultant by removing the first $i$ columns corresponding to $p$, the first $i$ columns corresponding to $q$, the top $i$ rows and the $i$ rows just above the last row. 
\end{definition}

It is known that $p,q$ have a greatest common divisor of degree $i$ if and only if $\mathrm{Subres}_j(p,q)(x)$ is zero for $j<i$ but non-zero for $j=i$ \cite[Cor. 7.7.9]{Algorithmic_Algebra}. 

\section{Two variables}\label{sec:two-variables}
We first investigate Conjecture~\ref{conj:Non-vanishing_tails} in the case of forms
in two variables. In this case, it is known that both Fr\"oberg's conjecture \cite[p. 129]{froberg1985inequality} and Moreno-Socías's conjecture \cite[Prop. 4.2]{MorenoSociasConjecture} are known to hold. We begin by describing the consequences of
these results for the structure of the generic
Gr\"obner basis.

\begin{proposition}
Let $I=(f_1,\dots, f_r)$ be minimally generated by generic forms of degree $d_1\leq \dots \leq d_r$ in $R=\mathbf{k}[x,y]$. Then a Gr\"obner basis for $I$ can be obtained by choosing all columns in the Macaulay matrix up to the socle degree and then picking the remaining monomials in the next degree. 
\end{proposition}

\begin{proof}
From \cite[p. 131]{froberg1985inequality}, we get that $R/I$ has socle degree 
\[
\lceil D \rceil -2 = \left\lceil \frac{\sum_{i=1}^r d_i}{r-1} \right\rceil -2
\]
and attains Fr\"oberg's conjectured Hilbert series. Since $R/I$ is a quotient of $R/(f_1,f_2)$, its socle
degree is at most $d_1+d_2-2$. Hence, by Fr\"oberg's
formula for the Hilbert series, if
$\lceil D \rceil -2\geq d\geq d_r$, then
\[
\dim_{\mathbf{k}}(I_d) = \sum_{i=1}^r(d-d_i+1) = r(d+1) - \sum_{i=1}^r d_i
\]
since each form $f_i$ gives rise to $(d-d_i+1)$ new forms in degree $d$. This is thus also the number of columns in the Macaulay matrix in degree $d$. If $d<d_r$, then we can just assume we have fewer forms in $I$ and continue in the same way. Next, as $\dim_k(R_d)=d+1$, a computation gives that the Macaulay matrix has more rows than columns in degree $d$ as long as $D\geq d+1$. Hence, up to and including the socle degree, the Macaulay matrix will always have more rows than columns and the number of columns is the dimension of the ideal. Since $I$ has an almost revlex initial ideal, it follows from Corollary \ref{cor:GB_description_from_matrix} that all Gr\"obner basis elements of degrees at most the socle degree can be obtained from the Macaulay matrix by choosing all columns and the first rows in reverse lexicographic order. Finally, in the degree after the socle degree, $\lceil D \rceil -1$, all remaining monomials in that degree that are not covered by earlier Gr\"obner basis elements can be picked to be in the Gr\"obner basis since they are in the ideal. 
\end{proof}

Since the shape of the Gr\"obner basis gives information about the initial ideal and the Hilbert series, one could also first establish how the generic Gr\"obner basis looks like without using that we know that generic ideals in two variables satisfy the Fröberg och Moreno-Socías conjectures. This is exactly the content of the next result.

\begin{proposition}\label{prop:GB_verification_2_vars}
Let $I=(f_1,\dots, f_r)$ be minimally generated by generic forms of degree $d_1\leq \dots \leq d_r$ in $R=\mathbf{k}[x,y]$ and let $M(f_1,\dots, f_r;d)$ be the Macaulay matrix in degree $d$ with rows ordered in reverse lexicographic order. Then $R/I$ has socle degree given by
\[
\lceil D \rceil -2 = \left\lceil \frac{\sum_{i=1}^r d_i}{r-1} \right\rceil -2
\]
and the maximal leading principal minor of $M(f_1,\dots, f_r;d)$ is non-zero for $d$ at most the socle degree. In particular, this implies Fr\"oberg's conjecture and Moreno-Socías's conjecture in two variables.
\end{proposition}

\begin{proof}
We know that $M(f_1,\dots, f_r;d)$ has $d+1$ rows and $\sum_{i=1}^r(d-d_i+1) = r(d+1) - \sum_{i=1}^r d_i$ columns. Hence when $d\leq \lceil D \rceil -2$, there are at least as many rows as columns. We will prove the socle degree statement by induction on $r$. For $r=2$, the socle degree of $R/I$ is well known to be $d_1+d_2-2$ as it is a complete intersection. Assume the socle degree formula holds for at most $r-1$ forms. Next, say $f_i$ has coefficients $a_{i,j}$ where $j=0,\dots, d_i$. The leading principal minor of $M(f_1,\dots, f_r;d)$ then has a main diagonal consisting of first $(d-d_1+1)$ occurrences of $a_{1,0}$, then $(d-d_2+1)$ occurrences of $a_{2,d-d_1+1}$, and so on where the rows of $f_i$ give $(d-d_i+1)$ occurrences of $a_{i, (i-1)(d+1)-d_1-d_2-\cdots - d_{i-1}}$. This gives the unique monomial
\begin{equation}\label{eq:determinant_diagonal}
\prod_{i=1}^r(a_{i, (i-1)(d+1)-d_1-d_2-\cdots - d_{i-1}})^{d-d_i+1}
\end{equation}
in the expansion of the minor. To prove that this is a non-zero term, we need to show that
\[
d_i\geq (i-1)(d+1) - \sum_{j=1}^{i-1} d_j
\]
for all $d$ up to the claimed socle degree. However, we see that it suffices to show it for this largest value of $d$, which after rewriting becomes
$
\textstyle{\frac{\sum_{j=1}^i d_j}{i-1} \geq \left\lceil \frac{\sum_{j=1}^r d_j}{r-1} \right\rceil -1.}
$
This is clearly true for $i=r$. If we can show that
\begin{equation}\label{eq:socle_ineq}
\frac{\sum_{j=1}^i d_j}{i-1} \geq \frac{\sum_{j=1}^{i+1} d_j}{i}
\end{equation}
for $i<r$, then we have proven the desired inequality for all $i\leq r$. Rewriting gives that \eqref{eq:socle_ineq} is equivalent to
\[
\frac{\sum_{j=1}^i d_j}{i-1} \geq d_{i+1}.
\]
By assumption, we have that $\left\lceil \frac{\sum_{j=1}^i d_j}{i-1} \right\rceil -2$ is the socle degree of $(f_1,\dots, f_i)$. Since $(f_1,\dots, f_r)$ is minimally generated by $f_1,\dots, f_r$, this gives that 
\[
\left\lceil \frac{\sum_{j=1}^i d_j}{i-1} \right\rceil -2 \geq d_{i+1}.
\]
Since $\frac{\sum_{j=1}^i d_j}{i-1}$ is larger than $\left\lceil \frac{\sum_{j=1}^i d_j}{i-1} \right\rceil -2$, we have thus proven the claimed inequality. That is, \eqref{eq:determinant_diagonal} gives a non-zero term in the leading principal minor of $M(f_1,\dots, f_r;d)$ for $d$ up to $\lceil D \rceil -2$. Hence we have a reverse lexicographic initial ideal up to this degree. 

We are left to show that $\lceil D \rceil -2$ is in fact the socle degree of $I$. We know that in degree $\lceil D \rceil-1$, there are at least as many columns of $M(f_1,\dots, f_r;\lceil D \rceil-1)$ as rows. Hence if we show that $M(f_1,\dots, f_r;\lceil D \rceil-1)$ has a non-zero maximal minor, then $(R/I)_{\lceil D \rceil-1}=0$ and we will have shown that $\lceil D \rceil-2$ is the socle degree of $R/I$. 

The number of columns that needs to be removed from $M(f_1,\dots, f_r;\lceil D \rceil-1)$ to get a square matrix is 
$
t=r\lceil D \rceil - \lceil D \rceil - \sum_{i=1}^rd_i
$
which can be checked satisfies $0\leq t \leq r-2$. We now claim that a non-zero minor of $M(f_1,\dots, f_r;\lceil D \rceil-1)$ can be obtained by removing the last column coming from each $f_i$ for the first $t$ forms. The main diagonal then gives the factors $a_{i,(i-1)(\lceil D \rceil-1)-d_1-\cdots - d_{i-1}}$ in all columns corresponding to $f_i$ where $i\leq t+1$ and $a_{i,(i-1)(\lceil D \rceil-1) + (i-1-t)-d_1-\cdots - d_{i-1}}$ in all columns corresponding to $f_i$ where $i\geq t+2$. As before, this gives a non-zero term if we can show that the second index in both cases are not more than $d_i$. In the first case we need that $(i-1)(\lceil D \rceil-1)\leq \sum_{j=1}^id_j$. But using \eqref{eq:socle_ineq}, we have 
\[
(i-1)(\lceil D\rceil-1)
= (i-1)\left(\left\lceil\frac{\sum_{j=1}^r d_j}{r-1}\right\rceil-1\right)
\leq (i-1)\left(\left\lceil\frac{\sum_{j=1}^i d_j}{i-1}\right\rceil-1\right)
\leq \sum_{j=1}^i d_j.
\]
Finally, after simplification, the required inequality when $i\geq t+2$ becomes
\begin{equation}\label{eq:diag_criterion_2}
\sum_{j=i+1}^rd_j \leq (r-i)\lceil D \rceil.
\end{equation}
This is clearly true when $i=r$. When $i=r-1$, it suffices to show that $d_r\leq D$, which can be simplified to $(r-2)d_r \leq \sum_{j=1}^{r-1}d_j$. The latter is then true by the same socle degree argument as in the proof of \eqref{eq:socle_ineq}. Assume now that $i<r-1$ and rewrite \eqref{eq:diag_criterion_2} as
$
\frac{\sum_{j=i+1}^rd_j}{r-i}\leq \lceil D \rceil. 
$
If we can show that
\[
\frac{\sum_{j=i}^rd_j}{r-i+1} \leq \frac{\sum_{j=i+1}^rd_j}{r-i},
\]
then \eqref{eq:diag_criterion_2} follows from the $i=r-1$ case. But this is equivalent to 
$
\sum_{j=i+1}^rd_j \geq (r-i)d_i,
$
which is true since we assumed that $d_1\leq d_2 \leq \cdots \leq d_r$. Hence we have proven that $M(f_1,\dots, f_r;\lceil D \rceil-1)$ has a non-zero maximal minor, that the socle degree of $R/I$ is $\lceil D \rceil-2$ and that Fröberg's conjecture and Moreno-Socías's conjecture hold in two variables.
\end{proof}

Combining Proposition \ref{prop:GB_verification_2_vars} with Corollary \ref{cor:GB_description_from_matrix} give the shape for a generic Gr\"obner basis in two variables since it verifies that the conjectured leading coefficients are all non-zero generically. One can then ask if even more is true --  is Conjecture \ref{conj:Non-vanishing_tails} about maximal support true in this case? Since we know that the coefficients of the remaining terms of the Gr\"obner basis elements are also described by minors of a Macaulay matrix, we can use the same strategy as in the proof of Proposition \ref{prop:GB_verification_2_vars} to get that they are all generically non-zero.

\begin{theorem}\label{thm:Non-vanishing_tails_n=2}
Let $I=(f_1,\dots, f_r)$ be minimally generated by generic forms of degree $d_1\leq \dots \leq d_r$ in $R=\mathbf{k}[x,y]$ and let $g$ be an element of degree $d$ of the minimal
Gr\"obner basis constructed in Corollary~\ref{cor:GB_description_from_matrix}.
Then any monomial of degree $d$ outside $\mathrm{in}(I)$ has a non-zero coefficient in $g$. In particular, Conjecture \ref{conj:Non-vanishing_tails} is true in two variables. 
\end{theorem}

\begin{proof}
We may assume that $d$ is at most the socle degree $\left\lceil \frac{\sum_{i=1}^r d_i}{r-1} \right\rceil -2$ since the only Gr\"obner basis elements in higher degrees lie in the degree above and are given by single monomials. By Proposition \ref{prop:GB_verification_2_vars}, it follows from Corollary \ref{cor:GB_description_from_matrix} that $g$ is given by
\[
g=[1\cdots D]_d m_j + (-1)^{D+j}\left(\sum_{i=D+1}^{d+1}[1\cdots \hat{j}\cdots D \; i]_d m_i \right)
\]
where $m_i$ denotes the $i$:th largest monomial of degree $d$ in revlex order and $D=r(d+1)-\sum_{i=1}^rd_i$ is the number of columns of $M(f_1,\dots, f_r;d)$. To prove the proposition, it thus suffices to show that any minor of $M(f_1,\dots, f_r;d)$ of the form $[1\cdots \hat{j}\cdots D \; i]_d$ is non-zero. Similar to the proof of Proposition \ref{prop:GB_verification_2_vars}, we will show that the diagonal gives a unique and non-zero term in the expansion of the determinant. 

For the uniqueness, we see that if column $j$ is one of the columns indexed by a multiple of $f_p$, then we get factors $a_{\ell, (\ell-1)(d+1)-d_1-\cdots-d_{\ell-1}}$ from all columns corresponding to $f_{\ell}$ with $\ell<p$ and $a_{\ell, (\ell-1)(d+1) + 1 -d_1-\cdots-d_{\ell-1}}$ from all columns corresponding to $f_{\ell}$ with $\ell>p$, except for the last column, and these terms appear only on this diagonal. For the columns coming from $f_p$, the main diagonal gives some terms of the form $a_{p, (p-1)(d+1)-d_1-\cdots-d_{p-1}}$ and some of the form $a_{p, (p-1)(d+1) + 1 -d_1-\cdots-d_{p-1}}$, and taking the main diagonal is the unique way to get only terms of that form from columns coming from $f_p$. Since the term $a_{r,i-d+d_r-1}$ at the end of the diagonal is then forced, we have uniqueness. 

We now need to show that all chosen factors are non-zero. For the term $a_{\ell, (\ell-1)(d+1)-d_1-\cdots-d_{\ell-1}}$, this was done in the proof of Proposition \ref{prop:GB_verification_2_vars}. For the last term $a_{r,i-d+d_r}$ we have that $i-d+d_r\leq d_r$ since it lies in the last column. To show $i-d+d_r\geq 0$, it suffices to show that $D-d+d_r\geq 0$. Rearranging and recalling that we can assume that $d\geq d_r$ (since otherwise the Macaulay matrix would not have any columns coming from $f_r$), it suffices to show $(r-1)(d_r+1)+1 \geq d_1+\cdots + d_{r-1}$. But since $d_1\leq \cdots \leq d_r$, we have
$
\sum_{\ell=1}^{r-1}d_{\ell} \leq (r-1)d_{r-1} \leq (r-1)(d_r+1)+1
$
as desired. Finally, to get that factors of the form $a_{\ell, (\ell-1)(d+1) + 1 -d_1-\cdots-d_{\ell-1}}$ are non-zero, we need that $(\ell-1)(d+1) + 1 -d_1-\cdots-d_{\ell-1} \leq d_{\ell}$. It suffices to prove it for the largest value of $d$, the socle degree, so inserting it and simplifying gives the required inequality
\begin{equation}\label{eq:minor_diag_tail_ineq}
\left\lceil \frac{\sum_{s=1}^r d_s}{r-1} \right\rceil -1 + \frac{1}{\ell-1} \leq \frac{\sum_{s=1}^{\ell} d_s}{\ell-1}
\end{equation}
When $\ell=r$, \eqref{eq:minor_diag_tail_ineq} follows from the fact that 
$
\textstyle{\left\lceil \frac{a}{b} \right\rceil-1+\frac{1}{b} \leq \frac{a}{b}}
$
for integers $a,b$. It now suffices to show that
\[
\frac{\sum_{s=1}^{\ell} d_s}{\ell-1} - \frac{1}{\ell-1} \geq \frac{\sum_{s=1}^{\ell+1} d_s}{\ell} - \frac{1}{\ell}
\]
to prove \eqref{eq:minor_diag_tail_ineq} for all $\ell<r$. After simplifying, the inequality becomes $\frac{\sum_{s=1}^{\ell} d_s}{\ell-1} -1 \geq d_{\ell+1}$, which follows since we know that 
$
d_{\ell+1} \leq \left\lceil \frac{\sum_{s=1}^{\ell} d_s}{\ell-1} \right\rceil -2
$
since $d_{\ell+1}$ must be at most the socle degree of $(f_1,\dots, f_{r})$. Hence we are done.
\end{proof}

In the case of a complete intersection, 
we can make some further observations. 
As mentioned in the introduction, the recursive description of this Gröbner basis appeared in \cite{aguirre_etal}. Here we are able to give a direct description of it. 

\begin{proposition}\label{prop:GB_for_CI_n=2}
Let $f_1, f_2$ be two generic forms in $\mathbf{k}[x,y]$ of degrees $d_1\leq d_2$, respectively, and set $r=d_2-d_1+1$. Then the initial ideal of $I=(f_1,f_2)$~is~given~by
\[
\mathrm{in}(I)=(x^{d_1}, x^{d_1-1}y^r, x^{d_1-2}y^{r+2},\dots, y^{r+2(d_1-1)})
\]
and the Gr\"obner basis of $I$ is given by $\{g_0,\dots, g_{d_1}\}$ where
\[
g_0=\begin{cases}
f_1 & \text{ if } d_1<d_2 \\
[12]_{d_1}x^{d_1} - \left(\sum_{i=3}^{d_1+1}[2i]_{d_1}x^{d_1-i+1}y^{i-1} \right) & \text{ if } d_1=d_2
\end{cases}
\]
and
\[
g_k = [1\cdots (r+2k-1)]_{d_2+k-1} x^{d_1-k}y^{r+2(k-1)} + \sum_{i=r+2k}^{d_2+k}[1\cdots (r+2(k-1)) i]_{d_2+k-1} x^{d_2+k-i}y^{i-1}
\]
for $k=1,2,\dots, d_1$.
\end{proposition}

\begin{proof}
We know from Proposition \ref{prop:GB_verification_2_vars} that the leading coefficients of all $g_i$ are non-zero. Hence from Corollary \ref{cor:GB_description_from_matrix} it follows that they form the Gr\"obner basis for $I$ if we can establish the claimed initial ideal. Set $$J=(x^{d_1}, x^{d_1-1}y^r, x^{d_1-2}y^{r+2},\dots, y^{r+2(d_1-1)}).$$ We know $J\subseteq \mathrm{in}(I)$. To get the reverse inclusion we note that for each $0\leq a\leq d_1-1$, the smallest exponent $b$ such that $x^ay^b$ lies in $J$ is $b=d_2+d_1-2a-1$. Hence the standard monomials of $J$ are
$x^ay^b$ where $0\leq a\leq d_1-1$ and $0\leq b<d_1+d_2-2a-1$.
Therefore, the total number of monomial outside $J$ is
\[
\dim_{\mathbf{k}}(R/J)=\sum_{a=0}^{d_1-1}(d_1+d_2-2a-1)=d_1d_2.
\]
On the other hand, since $I$ is a complete intersection generated by forms of degree $d_1, d_2$, its Hilbert series is given by 
\[
\HS(R/I;t)=\frac{(1-t^{d_1})(1-t^{d_2})}{(1-t)^2} = (1+t+\cdots + t^{d_1-1})(1+t+\cdots + t^{d_2-1}),
\]
hence
\[
\dim_{\mathbf{k}}(R/I) = \HS(R/I;1) = d_1d_2.
\]
Since an ideal and its initial ideal have the same Hilbert function, this forces the equality $J=\mathrm{in}(I)$.
\end{proof}

The Gr\"obner basis elements $g_k$ obtained in Proposition \ref{prop:GB_for_CI_n=2} can also be obtained as subresultants of the dehomogenized generators.

\begin{proposition}\label{prop:Subresultants_CI_n=2}
Let $f_1, f_2$ be two generic polynomials in $\mathbf{k}[x,y]$ of degrees $d_1\leq d_2$, respectively, and $g_k$ be the Gr\"obner basis elements for $I=(f_1,f_2)$ as in Proposition \ref{prop:GB_for_CI_n=2}. Then, after dehomogenizing, $g_k$ is a subresultant of $f_1$ and $f_2$.~That~is,
\[
g_k(x,1) = \mathrm{Subres}_{d_1-k}(f_1(x,1),f_2(x,1))(x)
\]
for all $k=1,\dots, d_1$.
\end{proposition}

\begin{proof}
This follows from the definition of the subresultant by using linearity in the last row of the determinant. For details, see \cite[Sec. 7.7]{Algorithmic_Algebra}.
\end{proof}

Here in the case of a complete intersection in two variables, there are not so strict requirements for what the forms $f_1,f_2$ must satisfy to be general enough for Proposition \ref{prop:GB_for_CI_n=2} to apply. In fact, the following very special shape is enough.

\begin{proposition}\label{prop:linear_forms_enough_n=2}
Let $f_1=x^{d_1}$ and $f_2=(\alpha x+y)^{d_2}$ with $\alpha\neq 0$. Then the specialization of the Gr\"obner basis in Proposition \ref{prop:GB_for_CI_n=2}  with the coefficients of $f_1,f_2$ gives a Gr\"obner basis for $(f_1,f_2)$ and no leading coefficient in the specialization vanish.
\end{proposition}

\begin{proof}
It suffices to show that the specializations of the leading terms of all $g_i$ in Proposition \ref{prop:GB_for_CI_n=2} do not vanish to get that it gives the Gr\"obner basis for $(f_1,f_2)$. The supposed leading coefficient of a Gr\"obner basis element of degree $d$ where $d\geq d_2$ then has the first $d-d_1+1$ columns with only a diagonal of ones and the rest zeroes. Since the remaining $d-d_2+1$ columns all have entries of the form $\binom{d_2}{i}\alpha^{d_2-i}$, we get after expansion along the diagonal in the first half that we need the determinant
\[
\begin{vmatrix}
\binom{d_2}{j}\alpha^{j} & \binom{d_2}{j+1}\alpha^{j+1} & \cdots & \binom{d_2}{j+d-d_2}\alpha^{j+d-d_2} \\[0.5em]
\binom{d_2}{j-1}\alpha^{j-1} & \binom{d_2}{j}\alpha^{j} & \cdots & \binom{d_2}{j+d-d_2-1}\alpha^{j+d-d_2-1} \\
\vdots & \vdots & &\vdots \\
\binom{d_2}{j-d+d_2}\alpha^{j-d+d_2} & \binom{d_2}{j-d+d_2+1}\alpha^{j-d+d_2+1} & \cdots & \binom{d_2}{j}\alpha^{j} 
\end{vmatrix},
\]
where $j=d_2+d_1-(d+1)$, is non-zero. Here every expansion of the determinant gives a contribution to the factor $(\alpha^j)^{d-d_2+1}$. Thus it has the coefficient
\[
\begin{vmatrix}
\binom{d_2}{j} & \binom{d_2}{j+1} &  \cdots &\binom{d_2}{j+d-d_2} \\[0.5em]
\binom{d_2}{j-1} & \binom{d_2}{j} & \cdots  &\binom{d_2}{j+d-d_2-1} \\
\vdots & \vdots & &\vdots  \\
\binom{d_2}{j-d+d_2} & \binom{d_2}{j-d+d_2+1} & \cdots & \binom{d_2}{j} 
\end{vmatrix},
\]
which is well known, see e.g. \cite{Krattenthaler1999}, to equal the non-zero quantity
\[
\prod_{p=1}^{d_2+d_1-(d+1)}\prod_{q=1}^{d+1-d_1}\prod_{r=1}^{d+1-d_2}\frac{p+q+r-1}{p+q+r-2}. \qedhere
\]
\end{proof}

\section{The Generic Gr\"obner basis for complete intersections}\label{sec:conjectures}
We now turn to the study of generic Gr\"obner bases in
more than two variables. As observed by Pardue
\cite[p.~583]{pardue2010generic}, it suffices to establish
Moreno-Soc\'ias's conjecture for generic Artinian complete
intersections to get the conjecture for all families of generic ideals. This motivates our focus on this class of Artinian complete intersection.

In two variables, the columns of the Macaulay matrices
are linearly independent up to the socle degree, and the
initial ideal is a reverse lexicographic segment in each
degree. Consequently, the minors determining the
Gr\"obner basis elements are particularly easy to identify.
In more variables, the situation is more subtle.
While Moreno-Soc\'ias's conjecture predicts the rows
that should be selected, the presence of syzygies among
the generators makes the choice of columns less immediate.

\begin{example}\label{ex:n=4_d=2_first_half}
Consider a generic quadratic complete intersection given by $I=(f_1,f_2,f_3,f_4)$ in $R=\mathbf{k}[x_1,x_2,x_3,x_4]$. Since $\dim_{\mathbf{k}}(R/I)_4=1$ and $\dim_{\mathbf{k}}(R_4)=35$, we expect a maximal minor of $M(f_1,f_2,f_3,f_4;4)$ to have size $34$. However, $M(f_1,f_2,f_3,f_4;4)$ has $4\cdot \dim_{\mathbf{k}}(R_2)=40$ columns, so the question is what columns to use and which $6$ of them, induced by the Koszul relations, to disregard. 
\end{example}

So far, we do not have a confident guess for how to pick these columns in general. However, in the case of an Artinian complete intersection, we have a conjecture for what choices to make. Before we can state it, we need the following definition.

\begin{definition}\label{def:Alpha_and_beta}
Let $I=(f_1,\dots, f_n)$ be a generic complete intersection with degrees $\mathbf{d}$. We denote the monomials in the almost reverse lexicographic ideal $J_{\mathbf{d}}$, that is the predicted initial ideal of $I$ by Moreno-Socías, of degree $d$ by $\alpha_d$. Further, we denote by $\beta_d$ the set of forms $m\cdot f_i$ where $m$ is a monomial of degree $d-d_i$ and $m\notin (x_1^{d_1},\dots, x_{i-1}^{d_{i-1}})$.
\end{definition}

\begin{lemma}\label{lem:|beta|=|alpha|}
We have that $|\alpha_d|=|\beta_d|$ for any degree $d$ and degree sequence $\mathbf{d}$.
\end{lemma}

\begin{proof}
By construction, $|\alpha_d|=\dim_{\mathbf{k}}((J_{\mathbf{d}})_d)=\dim_{\mathbf{k}}((I_{\mathbf{d}})_d)$ where the ideal $I_{\mathbf{d}}=(x_1^{d_1},\dots, x_n^{d_n})$ is a monomial complete intersection. Clearly, $I_{\mathbf{d}}$ has a basis consisting of all monomials divisible by some $x_i^{d_i}$. We claim there is bijection $F$ from $\beta_d$ to the degree $d$ part of this basis where $F(m\cdot f_i)=m\cdot x_i^{d_i}$. It is injective since if $m\cdot x_i^{d_i}=m'\cdot x_{j}^{d_j}$ where $j>i$, then $x_i^{d_i}$ divides $m'$, which contradicts $m'\notin (x_1^{d_1},\dots, x_{j-1}^{d_{j-1}})$ from the construction of $\beta_d$. Conversely, for surjectivity, pick a monomial $m\in I_{\mathbf{d}}$ of degree $d$ and say $i$ is the lowest index such that $x_i^{d_i}$ divides $m$. Then $m'=m/x_i^{d_i}$ does not lie in $(x_1^{d_1},\dots, x_{i-1}^{d_{i-1}})$ and $F(m'\cdot f_i)=m$. Hence $|\beta_d|=\dim_{\mathbf{k}}((I_{\mathbf{d}})_d) = |\alpha_d|$. 
\end{proof}

Lemma~\ref{lem:|beta|=|alpha|} shows that the submatrix indexed by $\alpha_d$
and $\beta_d$ is square. To apply Corollary~\ref{cor:GB_description_from_matrix} we  also
need to verify that the columns indexed by $\beta_d$ form
a basis of the column space of the Macaulay matrix.

\begin{lemma}\label{lem:column_basis}
The columns indexed by $\beta_d$ form a basis of the
column space of the Macaulay matrix of a generic complete
intersection in degree $d$.
\end{lemma}

\begin{proof}
Under the specialization $f_i=x_i^{d_i}$,
these columns indexed by $\beta_d$ become distinct coordinate vectors
by the bijection constructed in Lemma~\ref{lem:|beta|=|alpha|}. Consequently, they are linearly independent for generic
choices of the generators. Moreover, by Lemma~\ref{lem:|beta|=|alpha|} and the Hilbert function of a
complete intersection, we have $|\beta_d|=|\alpha_d|
    =\dim_{\mathbf{k}}(I_d)=\operatorname{rank}M(f_1,\ldots,f_n;d).$ Hence the columns indexed by $\beta_d$ form a basis of
the column space of the Macaulay matrix.
\end{proof}

We can now state our conjecture for Gr\"obner bases for generic Artinian complete intersections.

\begin{conjecture}\label{conj:GB_for_CI_conj}
Let $(f_1,\dots, f_n)$ be a generic Artinian complete intersection in $\mathbf{k}[x_1,\dots, x_n]$ with degrees $\mathbf{d}$ where $d_1\leq \cdots \leq d_n$, $d$ an integer with $d_1\leq d \leq 1+\sum_{i=1}^n (d_i-1)$ and $\alpha_d$, $\beta_d$ as defined in Definition \ref{def:Alpha_and_beta}. Then the minor defined by $\alpha_d$ and $\beta_d$ of the Macaulay matrix $M(f_1,\dots, f_n;d)$ is non-zero. That is,
\[
[\alpha_d|\beta_d]\neq 0.
\]
Consequently, 
a degree reverse lexicographic Gr\"obner basis of $(f_1,\dots, f_n)$ has minimal generators given by all $g$ of the form
\[
g=[\alpha_d|\beta_d] m + \sum_{m'}(-1)^{s(m,m')}[(\alpha_d\setminus \{m\})\cup\{m'\}|\beta_d] m'
\]
where $m$ is a minimal generator of $(J_{\mathbf{d}})$ of degree $d$, the sum ranges over all monomials $m'$ of degree $d$ outside $(J_{\mathbf{d}})_d$ and $s(m,m')$ is the number of monomials in $\alpha_d\cup \{m'\}$ between $m$ and $m'$ in the reverse lexicographic order. The reduced reverse lexicographic Gr\"obner basis is then obtained by dividing all generators $g$ by their leading coefficient.
\end{conjecture}

The description of the Gr\"obner basis elements in Conjecture \ref{conj:GB_for_CI_conj} follows from the non-vanishing of the minors as explained in Corollary \ref{cor:GB_description_from_matrix}. The one part that could warrant a comment is the sign $s(m,m')$. This follows from that fact that in Corollary \ref{cor:GB_description_from_matrix}, all monomials in $\alpha_d$ were assumed to be the first $|\alpha_d|$ monomials indexing rows of the Macaulay matrix $M(f_1,\dots, f_n;d)$. In that case, expanding the minor $[(\alpha_d\setminus \{m\})\cup\{m'\}|\beta_d]$ along the row indexed by $m'$ always gives the same sign. This is no longer true when there might be monomials of $\alpha_d$ indexing rows below $m'$. Going through the proof of Proposition \ref{prop:General_GB_element_from_matrix}, $s(m,m')$ is the sign needed.

The fact that the columns indexed by $\beta_d$ form a basis
of the column space of the Macaulay matrix, Lemma~\ref{lem:column_basis} also allows us
to establish the converse implication.

\begin{proposition}\label{conj:equiv_Moreno}
For generic Artinian complete intersections, 
Conjecture~\ref{conj:GB_for_CI_conj} is equivalent to the
Moreno-Soc\'ias conjecture for the corresponding degree sequence.
\end{proposition}
  \begin{proof} 
  Suppose that $\mathrm{in}(I)=J_{\mathbf{d}}$. By the proof of
Proposition~\ref{prop:General_GB_element_from_matrix}, the coordinate
projection $I_d\longrightarrow\mathbf{k}^{\alpha_d}$ is an isomorphism.
Since the columns indexed by $\beta_d$ form a basis of $I_d$,
we obtain $[\alpha_d\mid\beta_d]\neq 0$.

Conversely, if all the distinguished minors are non-zero, these
projections are isomorphisms. Thus, for each minimal generator $m$
of $J_{\mathbf{d}}$ of degree $d$, there exists an element of $I_d$
of the form $m$ plus a linear combination of standard monomials
of $J_{\mathbf{d}}$. Since $J_{\mathbf{d}}$ is almost reverse
lexicographic, all these monomials are smaller than $m$. Hence
$J_{\mathbf{d}}\subseteq\mathrm{in}(I)$ and equality follows
from the equality of their Hilbert functions.
\end{proof}

\begin{corollary}
Conjecture \ref{conj:GB_for_CI_conj} is true when $n\leq 3$ or when the degree sequence $\mathbf{d}$, for $i=2,\dots, n$, satisfies
\[
d_i\geq \left(\sum_{j=1}^{i-1}d_j\right)-i-1.
\]
\end{corollary}

\begin{proof}
By Proposition \ref{conj:equiv_Moreno}, it suffices that Moreno-Socías conjecture is true to establish Conjecture \ref{conj:GB_for_CI_conj}. When $n=3$, this follows from \cite{cimpoeas2007generic}, while it follows from \cite{Generic} when the degree sequence inequalities are true.
\end{proof}

\begin{example}
Continuing Example~\ref{ex:n=4_d=2_first_half}, 
we have that the expected initial ideal is
\begin{align*}
J_{(2,2,2,2)}=\big(x_1^2,x_1x_2,x_2^2,x_1x_3,
x_2x_3^2,x_3^3,x_2x_3x_4,x_3^2x_4,
x_1x_4^3,x_2x_4^3,x_3x_4^3,x_4^5\big).
\end{align*}
Setting $V=\{x_1,x_2,x_3,x_4\}$, we obtain
\begin{align*}
\alpha_2 &=\{x_1^2, x_1x_2, x_2^2, x_1x_3\},\quad  \beta_2 = \{f_1,f_2,f_3,f_4\}\\
\alpha_3 &= (V\cdot \alpha_2) \cup \{x_2x_3^2, x_3^3, x_2x_3x_4, x_3^2x_4\},\quad \beta_3=V\cdot \beta_2\\
\alpha_4 &= (V\cdot \alpha_3)\cup \{x_1x_4^3, x_2x_4^3, x_3x_4^3\},\quad \beta_4 = (V\cdot \beta_3)\setminus\{x_1^2f_2, x_1^2f_3, x_2^2f_3, x_1^2f_4, x_2^2f_4, x_3^2f_4\} \\
\alpha_5&=(V\cdot \alpha_4)\cup\{x_4^5\},\quad \beta_5 = (V^3\cdot \beta_2)\setminus S
\end{align*}
where $S$ is the set of $24$ forms looking like $m\cdot f_i$ where $m$ is a monomial of degree $3$ in $(x_1^2, \cdots, x_{i-1}^2)$. One can verify by trying specific examples that the required minors from Conjecture~\ref{conj:GB_for_CI_conj} do not vanish. Hence a minimal Gr\"obner basis for $(f_1,f_2,f_3,f_4)$ is given by $\{g_1,\dots, g_{12}\}$ where
\begin{align*}
g_1&= [\alpha_2|\beta_2] x_1^2 -\left(\sum_{m'\notin \alpha_2}[(\alpha_2\setminus \{x_1^2\})\cup\{m'\}|\beta_2] m' \right) \\
g_2&= [\alpha_2|\beta_2] x_1x_2 +\left(\sum_{m'\notin \alpha_2}[(\alpha_2\setminus \{x_1x_2\})\cup\{m'\}|\beta_2] m' \right) \\
g_3&= [\alpha_2|\beta_2] x_2^2 -\left(\sum_{m'\notin \alpha_2}[(\alpha_2\setminus \{x_2^2\})\cup\{m'\}|\beta_2] m' \right) \\
g_4&= [\alpha_2|\beta_2] x_1x_3 -\left(\sum_{m'\notin \alpha_2}[(\alpha_2\setminus \{x_1x_3\})\cup\{m'\}|\beta_2] m' \right) \\
g_5&= [\alpha_3|\beta_3] x_2x_3^2 -\left(\sum_{i=1}^{4}[(\alpha_3\setminus \{x_2x_3^2\})\cup\{x_ix_4^2\}|\beta_3] x_ix_4^2 \right) \\
g_6&= [\alpha_3|\beta_3] x_3^3 +\left(\sum_{i=1}^{4}[(\alpha_3\setminus \{x_3^3\})\cup\{x_ix_4^2\}|\beta_3] x_ix_4^2 \right) \\
g_7&= [\alpha_3|\beta_3] x_2x_3x_4 -\left(\sum_{i=1}^{4}[(\alpha_3\setminus \{x_2x_3x_4\})\cup\{x_ix_4^2\}|\beta_3] x_ix_4^2 \right) \\
g_8&= [\alpha_3|\beta_3] x_3^2x_4 +\left(\sum_{i=1}^{4}[(\alpha_3\setminus \{x_3^2x_4\})\cup\{x_ix_4^2\}|\beta_3] x_ix_4^2 \right) \\
g_{8+j}&= [\alpha_4|\beta_4] x_jx_4^3 +(-1)^{j+1}[(\alpha_4\setminus \{x_jx_4^3\})\cup\{x_4^4\}|\beta_4] x_4^4  
\end{align*}
where $j=1,2,3$ and $g_{12} = [\alpha_5|\beta_5]x_4^5$.
\end{example}

One may also ask whether Conjecture \ref{conj:Non-vanishing_tails} 
holds in the setting of Artinian complete intersections. In this case, it takes the following form.

\begin{conjecture}\label{conj:Non-vanishing_tails_CI}
Let $I=(f_1,\ldots,f_n)$ be a generic Artinian complete
intersection in $\mathbf{k}[x_1,\ldots,x_n]$.
Then every element of the reduced Gr\"obner basis of $I$~has~maximal~support.
\end{conjecture} 
Assuming Conjecture~\ref{conj:GB_for_CI_conj}, this is equivalent to requiring
that the minor given by $[(\alpha_d\setminus\{m\})\cup\{m'\}\mid\beta_d]
    \neq0$ for every minimal generator $m$ of $J_{\mathbf{d}}$
of degree $d$ and every monomial $m'$ of degree $d$
outside $J_{\mathbf{d}}$.

\begin{theorem}\label{thm:equiv_conjectures}
Conjecture~\ref{conj:Non-vanishing_tails_CI} is equivalent to Conjecture~\ref{conj:Non-vanishing_tails}. In particular, it suffices to establish the maximal-support
conjecture for generic Artinian complete intersections.
\end{theorem}
\begin{proof}
Clearly Conjecture \ref{conj:Non-vanishing_tails} implies Conjecture \ref{conj:Non-vanishing_tails_CI}.
For the other direction, let $I=(f_1,\ldots,f_r)$ be a generic ideal in
$R=\mathbf{k}[x_1,\ldots,x_n]$.

Assume first that $r<n$ and fix a degree $d$. Since Conjecture~\ref{conj:Non-vanishing_tails_CI} is assumed
to hold for all degree sequences, we may freely choose the
degrees of the additional forms.
We therefore adjoin $n-r$ generic forms of degrees strictly larger
than $d$, 
obtaining a generic Artinian complete intersection
whose homogeneous components agree with those of $I$
through degree $d$.
Consequently, the reduced Gr\"obner basis elements of
degree $d$ and the standard monomials of that degree
are unchanged. Since $d$ was arbitrary, the claim follows from Conjecture~\ref{conj:Non-vanishing_tails_CI}. 

Now suppose that $r>n$.
Let $F_1,\ldots,F_r$ be generic forms of the prescribed
degrees in $S=\mathbf{k}[x_1,\ldots,x_r]$, and set
$K=(F_1,\ldots,F_r)$. Consider the projection
$\pi:S\longrightarrow R$
obtained by setting $x_{n+1}=\cdots=x_r=0$.
The forms $\pi(F_1),\ldots,\pi(F_r)$ are generic in $R$. 
Note that in the degree revlex every monomial involving one of the variables $x_{n+1},\ldots,x_r$ is smaller than every monomial of
the same degree involving only $x_1,\ldots,x_n$. So, it follows that $\mathrm{in}(\pi(K))
    =\mathrm{in}(K)\cap R.$ In particular, the non-zero images of the elements of
the reduced Gr\"obner basis of $K$ form the reduced
Gr\"obner basis of $\pi(K)$.
Since $\mathrm{in}(\pi(K))=\mathrm{in}(K)\cap R$, the standard monomials of $\pi(K)$ are precisely those
standard monomials of $K$ that survive under $\pi$.
By Conjecture~\ref{conj:Non-vanishing_tails_CI}, every standard monomial of the
corresponding degree occurs with a non-zero coefficient
in each reduced Gr\"obner basis element of $K$. Under $\pi$, all monomials involving any $x_i$ with $i>n$
vanish, while the coefficients of the remaining monomials
are unchanged. Hence every element of the reduced Gr\"obner basis of
$\pi(K)$ has maximal support, as desired. 
\end{proof}

Apart from the case of two variables, we have not been able to make any progress on Conjecture \ref{conj:Non-vanishing_tails_CI}. For a different question, one might wonder if one can restrict the families from where the polynomials are chosen and still get non-vanishing minors in Conjecture \ref{conj:GB_for_CI_conj}. Following Proposition~\ref{prop:linear_forms_enough_n=2}, one idea could be to look at powers of linear forms. However, they are not general enough.  

\begin{example}\label{ex:not}
Let $f_i = (a_{i,1}x_1 + a_{i,2}x_2 + a_{i,3}x_3+ a_{i,4}x_4)^3$ for $i=1,2,3,4$ be four cubes of general linear forms in four variables. Then $\mathrm{in}(f_1,f_2,f_3,f_4)$ is not almost reverse lexicographic. Indeed, $\mathrm{in}(f_1,f_2,f_3,f_4)$ contains the minimal generator $x_1x_3^3$ but not the larger monomial $x_2^2x_3^2$, hence it is not almost reverse lexicographic. This can also be seen by verifying that the minor $[\alpha_4]$ of the Macaulay matrix $M(f_1,f_2,f_3,f_4;4)$ consisting of all columns and the rows predicted by Moreno-Socías vanish. However, the minor $[(\alpha_4\setminus \{x_2^2x_3^2\}) \cup\{x_1x_3^3\}]$ is non-zero.
\end{example}

Hence one possible generalization of Proposition \ref{prop:linear_forms_enough_n=2} fails, but the proposition also indicates that it might suffice to choose the first forms to only include the first variables in the following way.

\begin{conjecture}\label{conj:first_variables_enough}
Let $h_1,\dots, h_n$ be generic polynomials with degrees $\mathbf{d}$ with the property that 
$
h_i \in \mathbf{k}[x_1,\dots, x_i] \subseteq 
\mathbf{k}[x_1,\dots, x_n].
$
Then all minors $[\alpha_d | \beta_d]$ in Conjecture \ref{conj:GB_for_CI_conj} are non-zero when taken from the Macaulay matrix $M(h_1,\dots, h_n;d)$. In particular, $\mathrm{in}(h_1,\dots, h_n)=J_{\mathbf{d}}$.
\end{conjecture}

Finally, we want to emphasize that all of the conjectures we have stated here are only for the degree reverse lexicographic order. For other monomial orders they can easily fail. Further, the next example also illustrates how subtle it can be
to verify the non-vanishing of the minors in
Conjecture~\ref{conj:GB_for_CI_conj} by inspection.

\begin{example}\label{ex:Lex_example}
Consider three generic polynomials $f_1,f_2,f_3$ with coefficients $a_i, b_i, c_i$ respectively of degree two in $\mathbf{k}[x_1,\dots, x_5]$ where we now use the degree lexicographic ordering on their monomials. Then the initial ideal $\mathrm{in}_{\text{lex}}(f_1,f_2,f_3)$ is not almost lexicographic since it has the minimal generator $x_2^3$ which is smaller than the monomial $x_1x_5^2$ that is not inside $\mathrm{in}_{\text{lex}}(f_1,f_2,f_3)$. This follows from a calculation that the minor of the Macaulay matrix $M(f_1,f_2,f_3;3)$ where the rows are picked in almost lexicographic order, given explicitly as 
\[
\scalebox{0.9}{$\begin{vmatrix}
a_1&0&b_1&0&0&0&c_1&0&0&0&0&0&0&0&0\\
a_2&a_1&b_2&b_1&0&0&c_2&c_1&0&0&0&0&0&0&0\\
a_3&a_2&b_3&b_2&0&0&c_3&c_2&0&0&0&0&0&0&0\\
a_4&0&b_4&0&a_1&b_1&c_4&0&c_1&0&0&0&0&0&0\\
a_5&a_4&b_5&b_4&a_2&b_2&c_5&c_4&c_2&0&0&0&0&0&0\\
a_6&0&b_6&0&a_4&b_4&c_6&0&c_4&0&0&0&0&0&0\\
a_7&0&b_7&0&0&0&c_7&0&0&a_1&b_1&c_1&0&0&0\\
a_8&a_7&b_8&b_7&0&0&c_8&c_7&0&a_2&b_2&c_2&0&0&0\\
a_9&0&b_9&0&a_7&b_7&c_9&0&c_7&a_4&b_4&c_4&0&0&0\\
a_{10}&0&b_{10}&0&0&0&c_{10}&0&0&a_7&b_7&c_7&0&0&0\\
a_{11}&0&b_{11}&0&0&0&c_{11}&0&0&0&0&0&a_1&b_1&c_1\\
a_{12}&a_{11}&b_{12}&b_{11}&0&0&c_{12}&c_{11}&0&0&0&0&a_2&b_2&c_2\\
a_{13}&0&b_{13}&0&a_{11}&b_{11}&c_{13}&0&c_{11}&0&0&0&a_4&b_4&c_4\\
a_{14}&0&b_{14}&0&0&0&c_{14}&0&0&a_{11}&b_{11}&c_{11}&a_7&b_7&c_7\\
a_{15}&0&b_{15}&0&0&0&c_{15}&0&0&0&0&0&a_{11}&b_{11}&c_{11}\\
\end{vmatrix},
$}\]
is identically zero, whereas replacing the last row,
indexed by $x_1x_5^2$, by the row indexed by $x_2^3$
gives a non-zero minor. Indeed, after eliminating the $x_1^2$-terms from $f_2$
and $f_3$, write $f_i=x_1\ell_i+q_i$ for $i=2,3$,
where $\ell_i,q_i\in\mathbf{k}[x_2,\ldots,x_5]$. Then $\ell_3f_2-\ell_2f_3=\ell_3q_2-\ell_2q_3$ contains no monomial divisible by $x_1$, proving the
vanishing of the first minor. Further, a computation gives that the second minor evaluates
to $\pm1$ under the specialization 
\[
f_1=x_1^2,\quad f_2=x_1x_2+x_4^2,\quad
    f_3=x_1x_3+x_2^2+x_4x_5.
\]
Consequently, 
the initial ideal contains $x_2^3$ but does not contain
the lexicographically larger monomial $x_1x_5^2$. Finally, adjoining one or two generic forms of degree at least
four does not change the degree-three component of the
ideal or its initial ideal.
Hence it is not a lexsegment ideal, and the failure can also be seen for an Artinian complete intersection.
Moreover, since $x_2^3$ is a minimal generator of the
initial ideal, the corresponding reduced Gr\"obner basis
element cannot contain the larger standard monomial
$x_1x_5^2$. Hence the lexicographic analogue of
Conjecture~\ref{conj:Non-vanishing_tails} also fails,
even for generic Artinian complete intersections.

Here it shall also be noted that initial ideals with respect to the degree lexicographic order has been studied before. For example, it has been noted already by Moreno-Socías that the lexicographic analogue of his conjecture does not hold \cite[p. 277]{MorenoSociasConjecture}. Further, \cite[Ex. 6.10]{Six-lectures} gives an example of the initial ideal with respect the the degree lexicographic order of two generic forms of degree three in four variables where one can see that $x_2^9$ is a generator of the ideal but the smaller monomial $x_1x_4^8$ is not in the ideal. In fact, the problematic monomial $x_2^9$ can be explained by \cite[Cor. 4.2]{CoxLittleOShea2015} where it is shown that if we have two generic forms of degree $a,b$ in four variables, then their initial ideal will contain the monomial $x_2^{ab}$.
\end{example}

\noindent{\bf Acknowledgments.} Computations with \texttt{Macaulay2}~\cite{M2} were essential for this investigation. Samuel Lundqvist was supported by the Swedish Research Council VR2022-04009. Fatemeh Mohammadi and Matthias Orth were partially supported by the FWO grants G0F5921N 
and by the KU Leuven grant iBOF/23/064. 

\medskip
\noindent{\bf AI statement.}
Since the main results of this paper were established before AI tools became relevant in mathematics, we chose not to use AI tools in the preparation~of~this~paper. 

\bibliographystyle{abbrv}
\bibliography{references.bib}

\bigskip
\footnotesize{\noindent\textbf{Authors' addresses}
\smallskip

\noindent Filip Jonsson Kling, Stockholm University
\hfill\texttt{filip.jonsson.kling@math.su.se}\par
\noindent Samuel Lundqvist, Stockholm University
\hfill\texttt{samuel@math.su.se}\par
\noindent Fatemeh Mohammadi, KU Leuven
\hfill\texttt{fatemeh.mohammadi@kuleuven.be}\par
\noindent Matthias Orth, KU Leuven
\hfill\texttt{matthias.orth@kuleuven.be}\par
}
\end{document}